\documentclass[10pt,reqno]{amsart}
\usepackage[letterpaper,hmargin=1.2in,vmargin=1in]{geometry}
\usepackage[T1]{fontenc}
\usepackage{lmodern}
\usepackage{microtype}
\usepackage{amssymb}
\usepackage{bbm}
\usepackage{enumitem}
\usepackage{tikz}
\usepackage[all]{xy}
\usepackage[hidelinks]{hyperref}

\setlist[enumerate]{font=\normalfont}

\newtheorem{theorem}{Theorem}[section]
\newtheorem{definition}[theorem]{Definition}

\newtheorem{lemma}[theorem]{Lemma}
\newtheorem{corollary}[theorem]{Corollary}
\theoremstyle{remark}
\newtheorem{remark}[theorem]{Remark}
\numberwithin{equation}{section}
\newcounter{proofstep}[theorem]
\newcommand{\proofstep}[1]{\refstepcounter{proofstep}\emph{Step~\theproofstep: #1.}}

\newcommand{\Z}{{\mathbbm Z}}

\newcommand{\R}{{\mathbbm R}}

\newcommand{\KH}{\mathrm{KH}}
\newcommand{\CKH}{C_{\mathrm{KH}}}
\newcommand{\XKH}{\mathcal{X}_{\mathrm{KH}}}
\newcommand{\Sq}{\mathrm{Sq}}

\newcommand{\KT}{K_{\mathrm{KT}}}

\newcommand{\repo}{\url{https://github.com/grlj/Khovanov-sliceness-obstruction}}

\begin{document}

\title[Khovanov homology obstructs smooth sliceness of the Conway knot]{Khovanov homology obstructs smooth sliceness of the Conway knot}
\author{Jernej Grlj}
\address{Department of Mathematics, University of Southern California, Los Angeles, CA 90089, USA}
\email{grlj@usc.edu}

\begin{abstract}
Piccirillo proved that the Conway knot is not smoothly slice by replacing it with another knot with the same zero-trace. We reprove that Conway knot is not slice by constructing a numerical obstruction computable on the Conway knot itself. The proof combines two structures on Khovanov homology that are compatible with concordances: Sano's operator $e$ on Khovanov homology and the Steenrod square $\Sq^2$ of Lipshitz and Sarkar. We use the same methodology to show that $40$ out of $55$ of the knots with at most $15$ crossings whose smooth slice status was left open by Dunfield and Gong are not smoothly slice.
\end{abstract}

\maketitle

\section{Introduction}

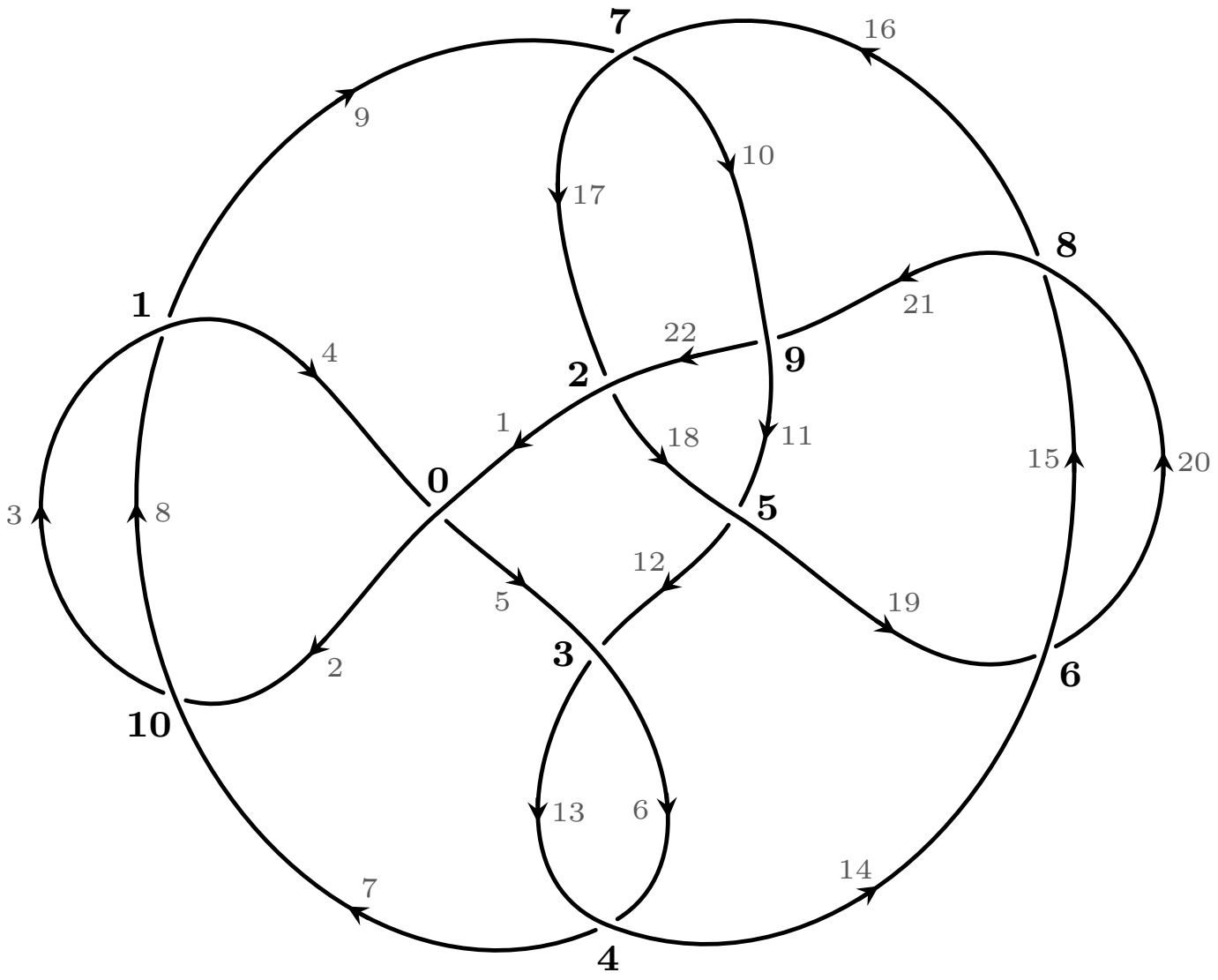
\begin{figure}[t]
\centering
\begin{tikzpicture}[line cap=round, k/.style={line width=0.9pt},
  cr/.style={inner sep=0pt, font=\fontsize{8}{9}\selectfont\bfseries},
  ed/.style={inner sep=0pt, black!65, font=\fontsize{6}{7}\selectfont}]
\draw[k] (-3.316,-1.524)
  .. controls (-4.540,-1.024) and (-4.547,0.734) .. (-3.300,1.216)
  .. controls (-2.460,1.540) and (-1.967,0.522) .. (-1.324,-0.114);
\draw[k] (-1.194,-0.235)
  .. controls (-0.821,-0.569) and (-0.396,-0.844) .. (-0.065,-1.221)
  .. controls (0.534,-1.903) and (0.688,-2.851) .. (0.090,-3.221);
\draw[k] (-0.074,-3.303)
  .. controls (-1.306,-3.829) and (-2.676,-2.932) .. (-3.230,-1.556)
  .. controls (-3.575,-0.697) and (-3.613,0.255) .. (-3.327,1.135);
\draw[k] (-3.268,1.305)
  .. controls (-2.731,2.720) and (-1.344,3.656) .. (0.052,3.288);
\draw[k] (0.221,3.235)
  .. controls (0.970,2.943) and (1.066,1.967) .. (1.214,1.121)
  .. controls (1.288,0.697) and (1.214,0.262) .. (1.013,-0.116);
\draw[k] (0.923,-0.265)
  .. controls (0.679,-0.618) and (0.269,-0.825) .. (-0.011,-1.153);
\draw[k] (-0.119,-1.295)
  .. controls (-0.638,-2.038) and (-0.677,-2.989) .. (0.011,-3.264)
  .. controls (1.378,-3.810) and (2.807,-2.743) .. (3.300,-1.215)
  .. controls (3.595,-0.302) and (3.581,0.679) .. (3.296,1.595);
\draw[k] (3.240,1.765)
  .. controls (2.734,3.154) and (1.287,3.953) .. (0.137,3.264)
  .. controls (-0.618,2.811) and (-0.377,1.775) .. (-0.004,0.866);
\draw[k] (0.067,0.704)
  .. controls (0.257,0.319) and (0.605,0.040) .. (0.971,-0.191)
  .. controls (1.729,-0.670) and (2.409,-1.551) .. (3.218,-1.250);
\draw[k] (3.378,-1.176)
  .. controls (4.483,-0.584) and (4.457,1.063) .. (3.269,1.680)
  .. controls (2.603,2.025) and (1.987,1.341) .. (1.300,1.143);
\draw[k] (1.129,1.103)
  .. controls (0.755,1.021) and (0.376,0.950) .. (0.031,0.782)
  .. controls (-0.454,0.547) and (-0.851,0.175) .. (-1.258,-0.176)
  .. controls (-1.904,-0.734) and (-2.341,-1.782) .. (-3.147,-1.581);
\draw[k,-stealth] (-0.564,0.408) -- (-0.706,0.297);
\draw[k,-stealth] (-2.102,-1.122) -- (-2.228,-1.251);
\draw[k,-stealth] (-4.232,-0.286) -- (-4.236,-0.106);
\draw[k,-stealth] (-2.278,0.951) -- (-2.150,0.825);
\draw[k,-stealth] (-0.725,-0.622) -- (-0.585,-0.735);
\draw[k,-stealth] (0.458,-2.284) -- (0.471,-2.464);
\draw[k,-stealth] (-1.780,-3.214) -- (-1.937,-3.126);
\draw[k,-stealth] (-3.514,-0.276) -- (-3.519,-0.096);
\draw[k,-stealth] (-2.016,2.912) -- (-1.863,3.007);
\draw[k,-stealth] (0.893,2.522) -- (0.956,2.353);
\draw[k,-stealth] (1.228,0.542) -- (1.195,0.365);
\draw[k,-stealth] (0.547,-0.655) -- (0.408,-0.769);
\draw[k,-stealth] (-0.508,-2.318) -- (-0.507,-2.498);
\draw[k,-stealth] (1.900,-3.072) -- (2.050,-2.973);
\draw[k,-stealth] (3.516,0.133) -- (3.514,0.313);
\draw[k,-stealth] (2.053,3.229) -- (1.894,3.313);
\draw[k,-stealth] (-0.360,2.296) -- (-0.351,2.116);
\draw[k,-stealth] (0.350,0.298) -- (0.479,0.173);
\draw[k,-stealth] (2.028,-0.983) -- (2.179,-1.080);
\draw[k,-stealth] (4.185,0.104) -- (4.184,0.284);
\draw[k,-stealth] (2.342,1.640) -- (2.180,1.561);
\draw[k,-stealth] (0.708,1.011) -- (0.533,0.966);
\node[cr] at (-1.254,0.073) {0};
\node[cr] at (-3.480,1.390) {1};
\node[cr] at (-0.203,0.870) {2};
\node[cr] at (-0.315,-1.230) {3};
\node[cr] at (0.020,-3.514) {4};
\node[cr] at (1.214,-0.132) {5};
\node[cr] at (3.488,-1.380) {6};
\node[cr] at (0.106,3.512) {7};
\node[cr] at (3.460,1.842) {8};
\node[cr] at (1.422,0.982) {9};
\node[cr] at (-3.423,-1.759) {10};
\node[ed] at (-0.767,0.503) {1};
\node[ed] at (-2.029,-1.333) {2};
\node[ed] at (-4.434,-0.191) {3};
\node[ed] at (-2.067,1.024) {4};
\node[ed] at (-0.773,-0.840) {5};
\node[ed] at (0.266,-2.398) {6};
\node[ed] at (-1.769,-2.991) {7};
\node[ed] at (-3.317,-0.171) {8};
\node[ed] at (-1.825,2.795) {9};
\node[ed] at (1.144,2.508) {10};
\node[ed] at (1.436,0.402) {11};
\node[ed] at (0.325,-0.540) {12};
\node[ed] at (-0.277,-2.417) {13};
\node[ed] at (1.873,-2.850) {14};
\node[ed] at (3.285,0.230) {15};
\node[ed] at (2.058,3.453) {16};
\node[ed] at (-0.125,2.207) {17};
\node[ed] at (0.582,0.393) {18};
\node[ed] at (2.237,-0.844) {19};
\node[ed] at (4.414,0.205) {20};
\node[ed] at (2.353,1.389) {21};
\node[ed] at (0.561,1.180) {22};
\end{tikzpicture}
\caption{The diagram $D_C$ of the Conway knot $C$, 11n34  in \cite{KA}. Its crossings are numbered $0,\dots,10$ (bold) and its edges $1,\dots,22$, in the direction of the orientation.}
\label{fig:conway}
\end{figure}

A knot is topologically slice if its Alexander polynomial is trivial \cite{FQ90}. Knots that are topologically slice but not smoothly slice led to first gauge-theory free constructions of exotic $\R^4$ utilizing Khovanov homology \cite{Ras10}. Determining whether a knot is smoothly slice is hard, the question of sliceness of Conway knot $C$ depicted in Figure~\ref{fig:conway} took decades to be resolved \cite{Con70, Pic20}. Piccirillo's proof that $C$ is not smoothly slice constructs a knot $C'$ with the same zero-trace as $C$, and shows that $C'$ is not slice using the $s$-invariant \cite{Ras10}. Recently, different proofs of $C$ not being slice appeared; in \cite{GP26} they used $4$-fold branched covers and in \cite{DonatoneKegelLewarkTruol2026} they used satellites of $C$ to show that $C$ has infinite concordance order.

In this paper we present a computable invariant $\delta$ (see Definition \ref{def:delta}) based on Khovanov homology which obstructs sliceness of a large set of knots. This quantity suffice to obstructs the sliceness of $C$. The obstruction $\delta$ is read off from the Khovanov complex of a knot diagram, by means of two structures on Khovanov homology that are compatible with knot concordances. 

The first structure is 
% an endomorphism $e$ of integral Khovanov homology 
due to Sano \cite{San26a,San26b}. This endomorphism is constructed using $y$-ified Khovanov homology, the ideas behind which originated in the work of Batson and Seed~\cite{BS15}. Gorsky and Hogancamp~\cite{GH22} introduced the $y$-ification of HOMFLY--PT homology. Cautis, Lauda and Sussan~\cite{CautisLaudaSussan2020} extended the results of \cite{GH22}. Modelled on the operators $F_k$ of Gorsky, Hogancamp and Mellit \cite{GHM24}, Sano's papers provide an endomorphism $e$ of Khovanov homology. Sano proves that the maps induced by knot concordances commute with $e$, and that for a smoothly slice knot $K$ the Khovanov homology of the unknot $\KH(U;R)$ is a graded direct summand of $\KH(K;R)$. With this criterion he shows that $29$ of the knots with at most $19$ crossings (only one out of $55$ with fewer than $15$ crossings) whose smooth slice status was left open by Dunfield and Gong \cite{DG25} are not slice. 

The second structure is the Steenrod square $\Sq^2\colon \KH^{i,j}(K;\Z/2)\to\KH^{i+2,j}(K;\Z/2)$ of Lipshitz and Sarkar. It comes from their stable homotopy refinement of Khovanov homology \cite{LS14a}, but it has an explicit formula on the Khovanov complex \cite{LS14c}, and commutes with cobordism maps \cite{LS14b}.

Both of the ingredients are crucial in showing that $C$ is not slice. The Conway knot satisfies Sano's criterion over $\Z$, and its Khovanov stable homotopy type is that of the slice Kinoshita--Terasaka knot (Remark~\ref{rem:both}). The necessity of both tools suggests that a spectrum refinement of $y$-ified Khovanov homology ought to carry more information than the spectrum of ordinary Khovanov homology.

We compute the value $\delta$ for knots beyond $C$ (see Section~\ref{sec:others}), demonstrating that $40$ out of $54$ knots with at most $15$ crossings whose slice status was open \cite{DG25}, among them 13n65 (Corollary~\ref{cor:forty}), which was one of the smallest known knots whose sliceness was unknown \cite{Man26}. This raises the question of whether $y$-ified $\mathfrak{sl}_n$ homologies or higher Steenrod operators detect more obstructions to sliceness (see also \cite[Remark~6.13]{San26b}).

\subsection*{Note on AI use}
%GPT Astra 6.2, Claude Fable 5.2
The author was discussing with LLMs a possible extension of \cite{San26b} via harmonic Khovanov spectrum \cite{GrljLauda2026}, during these conversations LLMs managed to push the ideas to prove that the Conway knot is not slice. The ideas from \cite{GrljLauda2026} were subsequently cleaned away to uncover the core framework which uses Steenrod operators \cite{LS14c}. This core mechanism was coded and the code was run for other knots whose sliceness status was unknown. Additionally, LLMs were used to draft, further iterate and refine the article.

\subsection*{Acknowledgments}
The author would like to thank Jaka Smrekar for introducing him to higher homological operations early on, Ciprian Manolescu and Taketo Sano for helpful comments on a preliminary version of this paper, and Aaron Lauda for all the great advising and continued support during his PhD studies in these unprecedented times. J.G.\ was partially supported by NSF grant DMS-2601214 and the Simons Foundation Collaboration Grant on New Structures in Low-Dimensional Topology MPS-LDT-00920756 and SFI-MPS-LDT-00014760-01, Simons Dissertation Fellowship in Mathematics SFI-MPS-SDF-00026689 and thanks the IPAM semester program \textit{Quantum Topology, Character Varieties, and Low-Dimensional Geometry} that supported the two through NSF grant DMS-2422832. This work was supported in part by a grant of access to OpenAI models through the ChatGPT for Academic Researchers program.  

\section{Khovanov homology and its \texorpdfstring{$y$}{y}-ification}\label{sec:khovanov-background}

In this section we recall Khovanov's categorification of the Jones polynomial \cite{Kho00} and its $y$-ification according to Sano \cite{San26a, San26b}, and fix conventions used throughout the paper. For Khovanov homology our exposition follows Bar-Natan~\cite{BN05}.

\subsection{The Khovanov complex}\label{ssec:khovanov-complex}

Let $D$ be a planar diagram of an oriented link $K$, with crossings numbered $0,\dots,N-1$. We fix a choice of PD data. Let $(a_1,a_2,a_3,a_4)$ be the four edges at a crossing, in counterclockwise order starting from the incoming edge of the under-strand. The $0$-smoothing of the crossing joins $a_1$ with $a_2$ and $a_3$ with $a_4$; the $1$-smoothing joins $a_1$ with $a_4$ and $a_2$ with $a_3$. When $K$ is a knot, we number the edges of $D$ by $1,\dots,2N$ along the orientation. A choice of smoothing at every crossing is recorded by a state $r=(r_0,\dots,r_{N-1}) \in \{0,1\}^N$, we write $|r|=\sum_c r_c$. The resulting crossingless diagram $D_r$ is a disjoint union of circles in the plane. The collection of all resolutions $r$ is the cube (of resolutions) $\{0,1\}^N$. 

Khovanov's cochain complex is built by replacing each circle of $D_r$ by a copy of the graded free abelian group $V=\Z[x]/(x^2)\cong\Z\langle 1,x\rangle$, with $q$-grading $\deg(1)=1$ and $\deg(x)=-1$. The group $V$ carries the structure of a graded commutative Frobenius algebra, with the multiplication $m\colon V\otimes V\to V$ of this ring and the comultiplication $\Delta_V\colon V\to V\otimes V$ given by $\Delta_V(1)=1\otimes x+x\otimes 1$ and $\Delta_V(x)=x\otimes x$. The enhanced states, a state $r$ together with a label $1$ or $x$ on each circle of $D_r$, form a basis of the complex. Let $n_+(D)$ and $n_-(D)$ denote the numbers of positive and negative crossings of $D$. An enhanced state has bidegree $(i,j)$ with
\[
 i=|r|-n_-(D),\qquad
 j=\#\{\text{circles labelled }1\}-\#\{\text{circles labelled }x\}+|r|+n_+(D)-2n_-(D).
\]
If $r'$ is obtained from $r$ by changing $r_c$ from $0$ to $1$, then $D_{r'}$ arises from $D_r$ by fusing two circles into one or by splitting one circle into two, and the component of the differential $\partial$ from $r$ to $r'$ is $(-1)^{r_0+\dots+r_{c-1}}$ times the map given by $m$ or by $\Delta_V$. Then $\partial$ has bidegree $(1,0)$, and $\partial^2=0$ \cite[Section~2]{BN05}. We denote this cochain complex by $C_{\mathrm{KH}}^{i,j}(D)$ and its tensor product with a commutative ring $R$ by $C_{\mathrm{KH}}^{i,j}(D;R)$. Its cohomology
\[
 \mathrm{KH}^{i,j}(K;R)=\mathrm H^i\bigl(C_{\mathrm{KH}}^{*,j}(D;R),\partial\bigr)
\]
is the link-invariant Khovanov homology~\cite{Kho00}. 
Multiplication by $x$ on a circle has bidegree $(0,-2)$, and for the unknot $U$ the group $\KH(U;R)$ is free on classes $1$ and $x$ of bidegrees $(0,1)$ and $(0,-1)$.

\subsection{Cobordism maps}\label{ssec:cobordisms}

A smooth oriented cobordism $S\subset\R^3\times[0,1]$ from $K_0$ to $K_1$ induces a homomorphism $F_S$ from $\KH^{i,j}(K_0;R)$ to $\KH^{i,j+\chi(S)}(K_1;R)$, the composition of the maps assigned to the Reidemeister and Morse moves in a movie of $S$. Up to sign it depends only on the isotopy class of $S$ relative to the boundary \cite{Jac04,Kho06,BN05}. In particular $F_S$ is well defined over $\Z/2$, where it is the reduction of the integral map. A concordance is a cobordism that is an annulus whose induce map preserves the bigrading. We let $\rho$ denote the reduction modulo two, that is $\rho:\KH^{i,j}(K;\Z) \rightarrow \KH^{i,j}(K;\Z/2)$.

\subsection{\texorpdfstring{$y$}{y}-ified Khovanov homology}\label{ssec:yification}

We use Sano's diagrammatic construction of $y$-ified Khovanov homology and its operator $e$~\cite{San26a,San26b}. Chandler and Gorsky~\cite{CG24} constructed reduced $y$-ified $\mathfrak{sl}_N$ homology via Rasmussen's spectral sequence, and Ballinger, Gorsky, Hogancamp and Wang~\cite{BGHW25} developed the unreduced $y$-ified $\mathfrak{gl}_N$ theory. For $N=2$, Sano identifies the two reduced theories over $\mathbb{Q}$, with their $e$-actions, after taking the mirror on the Khovanov side~\cite[Theorem~4] {San26a}.

% We recall Sano's $y$-ification of Khovanov homology \cite{San26a,San26b}. 
For a point $p$ of $D$ away from the crossings let $x_p$ be the basepoint action, that is the endomorphism of $\CKH(D)$ that multiplies the label of the circle containg $p$ by $x$. For a fixed base point $p$ we write $x$ or $x \cdot$ for the map induced on homology. For a crossing $c$ let $\chi_c$ be the endomorphism of $\CKH(D)$, of bidegree $(-1,-2)$, obtained by reversing the edges of the cube in the direction of $c$: if $r'$ arises from $r$ by changing $r_c$ from $0$ to $1$, the component of $\chi_c$ from $r'$ to $r$ is the saddle map from $D_{r'}$ to $D_r$, with the sign of the component of $\partial$ from $r$ to $r'$. This reverse saddle goes back to Bar-Natan~\cite{BN05Mutation}. Wehrli gives its relations over $\Z/2$ in~\cite{Weh10} (see also \cite[Lemma~2.3]{HN13}), and Baldwin, Levine and Sarkar give the homotopy \(\chi_c\) over \(\mathbb Z\) in~\cite{BLS17}. Setting $h=t=0$ in Propositions~3.1 and~3.2~\cite{San26a}, we obtain
\[
 \partial\chi_c+\chi_c\partial=x_p+x_q,\qquad \chi_c^2=0,\qquad \chi_c\chi_{c'}=-\chi_{c'}\chi_c,\qquad
 x_{p'}\chi_c=\chi_cx_{p'} ,
\]
where $p$ and $q$ lie on the two edges of one strand through $c$, and $c'\ne c$ and $p'$ are arbitrary.

Let $K_1,\dots,K_s$ be the components of $K$, and choose a base point $p_k$ on $K_k$ away from the crossings. Travel once along $K_k$ from $p_k$ in the direction of the orientation, and let $c_{k,0},c_{k,1},\dots,c_{k,N_k-1}$ be the crossings in the order in which they are met (any crossing of $K_k$ with itself occurs twice). Let $\epsilon$ be the standard admissible colouring of $D$ \cite[Section~3.2]{San26a}. It assigns a sign $\epsilon(a)=\pm1$ to every edge $a$ of $D$, in such a way that the sign changes along each strand at every crossing and differs on the two incoming edges of every crossing. Let $\epsilon_k$ be the sign of $\varepsilon$ at $p_k$, and put
\[
 \xi_k=\epsilon_k\sum_{0\le\mu<N_k}(-1)^\mu \chi_{c_{k,\mu}},\qquad
 u=\sum_{k=1}^{s}\ \sum_{0\le\mu<\nu<N_k}(-1)^{\mu+\nu}\chi_{c_{k,\mu}}\chi_{c_{k,\nu}} .
\]
The \emph{$y$-ified Khovanov complex} of $D$ is $y\CKH(D;R)=\CKH(D;R)\otimes_R R[y_1,\dots,y_s]$, where $y_k$ has bidegree $(2,2)$, with the differential $\partial_y$ and the operator $e$ given by
\[
 \partial_y=\partial \otimes 1 +\sum_{k=1}^{s}\xi_k \otimes y_k,\qquad
 e=u \otimes 1+2\sum_{k=1}^{s}\epsilon_kx_{p_k} \otimes \frac{\partial}{\partial y_k} ,
\]
of bidegrees $(1,0)$ and $(-2,-4)$. They satisfy $\partial_y^2=0$ and $e\,\partial_y=\partial_y\,e$ \cite[Section~3.6]{San26a}, \cite[Proposition~4.21]{San26b}. The homology $y\KH(K;R)$ of $y\CKH(D;R)$ is the \emph{$y$-ified Khovanov homology} of $K$. As a module over $R[y_1,\dots,y_s]$ with the endomorphism induced by $e$, $y\KH(K;R)$ depends only on the link $K$, up to isomorphism \cite[Theorem~3.39]{San26a}, \cite[Theorem~4.85]{San26b}. With compatible sign choices, specializing $y_k=\nu_k$ in $\partial_y$ recovers the filtered Khovanov complex with component weights $\nu_k$ of \cite[Section~2]{BS15}, as shown in~\cite[Propositions~4.9 and~4.10]{San26a}.

Now let $K$ be a knot, and let $c_0,c_1,\dots,c_{2N-1}$ be the crossings in the order in which they are met from the base point, so that every crossing occurs twice. The two occurrences of a crossing have opposite parity, hence $\xi_1=0$ \cite[Proposition~3.48]{San26a}. So $y\CKH(D;R)=\CKH(D;R)[y]$ with the differential $\partial$, and $y\KH(K;R)=\KH(K;R)[y]$. By~\cite[Corollary~3.49 and equation~(3.38)]{San26a}, the operator $e$ preserves the subcomplex $\CKH(D;R)$ of the elements of $y$-degree zero, on which it is
\begin{equation}\label{eq:e}
 e=\sum_{0\le \mu<\nu\le 2N-1}(-1)^{\mu+\nu}\,\chi_{c_\mu}\chi_{c_\nu}.
\end{equation}
This endomorphism of $\CKH(D;R)$, of bidegree $(-2,-4)$, commutes with $\partial$ \cite[Proposition~4.88]{San26b}. It is \emph{Sano's operator}, and we write $e_*$ for the map that it induces on $\KH(K;R)$.

\section{Sano's operator and the Steenrod square}\label{sec:structures}

From now we suppose that $K$ is an oriented knot and $D$ is a diagram of $K$ with $N$ crossings, in the notation of Section~\ref{sec:khovanov-background}.

\subsection{Sano's operator}
On the subcomplex of $y$-degree zero, Sano's $F_2$ restricts to $u_2=e$ as given in~\eqref{eq:e}~\cite[Corollary~4.90]{San26b}. The quadratic formula for $u_2$ on Rickard complexes is due to Gorsky, Hogancamp and Mellit~\cite[Theorem~1.6]{GHM24} (see \cite[Remark~4.4]{San26a}). Our quantum grading is the negative of that in \cite{San26b}, in which $e$ has bidegree $(-2,4)$.

The two occurrences of a crossing in the sequence $c_0,\dots,c_{2N-1}$ have opposite parity, hence the four terms of \eqref{eq:e} that involve two given crossings $c\ne c'$ cancel, unless $c$ and $c'$ alternate along the knot, in which case they add up to $\pm2\chi_c\chi_{c'}$. Thus $e$ is divisible by two as an endomorphism of $\CKH(D)$ and induces zero on $\KH(K;\Z/2)$ \cite[Remark~4.41]{San26b}.

The following theorem is the content of\cite[Corollary~4.92 and Theorems~4.91, 5.40, 5.42]{San26b}.

\begin{theorem}[Sano \cite{San26b}]\label{thm:sano}
Let $R$ be a commutative ring.
\begin{enumerate}[label=(\roman*)]
\item\label{itm:sano-invariance} The endomorphism $e_*$ of $\KH(K;R)$ induced by \eqref{eq:e} does not depend on the base point and commutes with the isomorphisms induced by Reidemeister moves.
\item\label{itm:sano-concordance} If $S$ is a concordance from $K_0$ to $K_1$, then $F_S\circ e_*=e_*\circ F_S$.
\item\label{itm:sano-reverse} If $S$ is the concordance from $U$ to $K$ obtained from a slice disk by removing a neighbourhood of an interior point and $\bar S$ is its reverse, then $F_{\bar S}\circ F_S=\pm1$ on $\KH(U;R)$.
\end{enumerate}
\end{theorem}

\subsection{The Steenrod square}
Lipshitz and Sarkar \cite{LS14a} associate with $D$ and every $q$-degree $j$ a $\mathrm{CW}$ spectrum $\XKH^j(D)$ whose reduced cellular cochain complex is $\CKH^{*,j}(D)$, and they prove that its stable homotopy type is an invariant of $K$. Hence $\KH^{*,j}(K;\Z/2)=\widetilde{\mathrm H}^*(\XKH^j(K);\Z/2)$ is a module over the Steenrod algebra. Here $\Sq^1$ is the Bockstein homomorphism, and $\Sq^2$ is the first operation that depends on the spectrum. $\Sq^2$ can be computed on the Khovanov complex without having to reference the  spectrum $\XKH^j(D)$ due to \cite[Section~2]{LS14c}. We provide a brief summary for completeness.
For an edge of the cube from $r$ to $r'$ that changes the crossing $c$ put $\varsigma(r,r')=\sum_{t<c}r_t$, and for a square face from $r$ to $r''$ that changes the crossings $c<c'$ put $f(r,r'')=\bigl(\sum_{t<c}r_t\bigr)\bigl(\sum_{c<t<c'}r_t\bigr)$, both modulo two. For enhanced states $y,y'$ write $y\prec y'$ if $y'$ occurs in $\partial y$. Let $\zeta$ be a cocycle in $\CKH^{i,j}(D;\Z/2)$, viewed as a set of enhanced states. For each enhanced state $y_1$ the set $\{y_0\in\zeta: y_0\prec y_1\}$ has even cardinality; choose a partition of it into pairs, and call a pair $\{y_0,y_0'\}$ oriented, from $y_0$ to $y_0'$ say, if $\varsigma$ agrees on the two edges into $y_1$. For an enhanced state $y_2$ of bidegree $(i+2,j)$ let $\Gamma_\zeta(y_2)$ be the graph whose vertices are the chains $y_0\prec y_1\prec y_2$ with $y_0\in\zeta$, in which $(y_0,y_1)$ and $(y_0',y_1)$ are joined if $\{y_0,y_0'\}$ is one of the chosen pairs, and $(y_0,y_1)$ and $(y_0,y_1')$ are joined if $y_1\ne y_1'$ are matched by the ladybug matching of \cite[Section~5.4]{LS14a}.
Then $\Gamma_\zeta(y_2)$ is a disjoint union of cycles. Let $\#\Gamma_\zeta(y_2)$ be the number of its components, $f(\Gamma_\zeta(y_2))$ the sum of the values of $f$ on the faces between $y_0$ and $y_2$ over the edges coming from the ladybug configurations, and $g(\Gamma_\zeta(y_2))$ the number of oriented edges that point in a fixed direction (either positive or negative according to $\varsigma$) of their cycle. 
By \cite[Theorem~2]{LS14c},
\begin{equation}\label{eq:sq2}
 \Sq^2[\zeta]=\Bigl[\,\sum_{y_2}\bigl(\#\Gamma_\zeta(y_2)+f(\Gamma_\zeta(y_2))
 +g(\Gamma_\zeta(y_2))\bigr)\,y_2\Bigr].
\end{equation}

\begin{theorem}[Lipshitz--Sarkar {\cite[Theorem~4]{LS14b}}]\label{thm:ls}
Let $S$ be a cobordism from $K_0$ to $K_1$ and let $\alpha$ be a stable cohomology operation on cohomology with coefficients in $\Z/2$. Then $\alpha\circ F_S=F_S\circ\alpha$ as maps from $\KH(K_0;\Z/2)$ to $\KH(K_1;\Z/2)$.
\end{theorem}

\section{The slice-disk condition and the quantity \texorpdfstring{$\delta$}{delta}}\label{sec:slice}
We present an obstruction for smoothly slice knots that combines the ideas of the previous sections.

\begin{theorem}\label{thm:slice}
Let $K$ be a smoothly slice knot. Then there are a class $w\in\KH^{0,1}(K;\Z)$ and a homomorphism $g\colon\KH^{0,-1}(K;\Z)\to\Z$ such that
\begin{enumerate}[label=(\alph*)]
\item\label{itm:slice-primitive} $w$ generates a direct summand of $\KH^{0,1}(K;\Z)$ isomorphic to $\Z$;
\item\label{itm:slice-kernel} $e_*w=0$ in $\KH^{-2,-3}(K;\Z)$;
\item\label{itm:slice-square} $\Sq^2(\rho (w))=0$ in $\KH^{2,1}(K;\Z/2)$;
\item\label{itm:slice-pairing} $g(x \cdot w)=\pm1$, and $g\circ e_*=0$ on $\KH^{2,3}(K;\Z)$.
\end{enumerate}
\end{theorem}

\begin{proof}
Let $\Sigma\subset B^4$ be a smooth slice disk for $K$, let $S$ be the concordance from $U$ to $K$ obtained by removing a small ball around an interior point of $\Sigma$. Let $\bar S$ denote the inverse concordance of $S$.
% , and let $\bar S$ be the inverse concordance.
Set $w=F_S(1)\in\KH^{0,1}(K;\Z)$ and $\rho(w)=F_S(\rho(1))$. The homomorphism $g$ is defined by $F_{\bar S}(z)=x \cdot g(z)$ for $z\in\KH^{0,-1}(K;\Z)$.

Using this $w$, the parts \ref{itm:slice-primitive}, \ref{itm:slice-kernel} and~\ref{itm:slice-pairing} follow from~\cite[Theorem~5.42]{San26b}. Note that \ref{itm:slice-pairing} implies \ref{itm:slice-primitive}. To prove \ref{itm:slice-square}, consider $F_S$ as a map over the coefficients $\Z/2$. Theorem~\ref{thm:ls} gives $\Sq^2(\rho( w))=F_S(\Sq^2(\rho(1)))$ which vanishes because $\KH^{2,1}(U;\Z/2)=0$.
% For \ref{itm:slice-pairing}, since $\KH^{0,-1}(U;\Z)=\Z x$, a homomorphism $g$ is defined by $F_{\bar S}(z)=g(z)\,x$ for $z\in\KH^{0,-1}(K;\Z)$. By \cite[Theorem~5.40]{San26b} the maps of concordances commute with $x$ as well, up to sign. Hence $F_{\bar S}(x \cdot w)=\pm xF_{\bar S}(w)=\pm x$ by part~\ref{itm:sano-reverse} of Theorem~\ref{thm:sano}, and $F_{\bar S}\circ e_*=e_*\circ F_{\bar S}=0$ on $\KH^{2,3}(K;\Z)$, because $\KH^{2,3}(U;\Z)=0$.
\end{proof}

The conditions of Theorem~\ref{thm:slice} can be tested on any knot. 
% As stated, condition~\ref{itm:slice-pairing} implies \ref{itm:slice-primitive}, so the question is whether \ref{itm:slice-kernel}, \ref{itm:slice-square} and \ref{itm:slice-pairing} can be satisfied together. 
This can be measured by an integer. The following definition makes it clear how $\Sq^2$ enters the picture (and extends the results in~\cite[Theorem~5.42]{San26b}) by imposing additional restrictions on the classes $w\in\KH^{0,1}(K;\Z)$. 

\begin{definition}\label{def:delta}
Let $K$ be a knot, and put
\begin{align*}
 A(K)&=\{\,w\in\KH^{0,1}(K;\Z) : e_*w=0,\ \Sq^2(\rho w)=0\,\},\\
 \Gamma(K)&=\{\,g\in\operatorname{Hom}(\KH^{0,-1}(K;\Z),\Z) : g\circ e_*=0\ \text{on}\ \KH^{2,3}(K;\Z)\,\}.
\end{align*}
Note that $(w,g)\mapsto g(x \cdot w)$ defines a bilinear pairing $A(K)\times\Gamma(K)\to\Z$. Suppose that $w_1,\dots,w_m$ generate $A(K)$ and $g_1,\dots,g_n$ generate $\Gamma(K)$, we define
\begin{equation}\label{eq:delta}
 \delta(K)=\gcd\bigl\{\,g_j(x \cdot w_i) : 1\le i\le m,\ 1\le j\le n\,\bigr\}\ \ge 0 ,
\end{equation}
with $\delta(K)=0$ if $g_j(x\cdot w_i)=0$ for all $i$ and $j$. By Sections \ref{sec:khovanov-background} and \ref{sec:structures}, $\delta(K)$ does not depend on the knot diagram.
\end{definition}

The following lemma says that $\delta(K) \neq 1$ implies that $K$ and its mirror image are not smoothly slice and gives a weaker obstruction in the form of \eqref{eq:simple}.

\begin{lemma}\label{lem:delta}
Let $K$ be a knot.
\begin{enumerate}[label=(\arabic*)]
\item\label{itm:delta-unit} A pair $(w,g)$ with \ref{itm:slice-primitive}--\ref{itm:slice-pairing} of Theorem~\ref{thm:slice} exists if and only if $\delta(K)=1$.
\item\label{itm:delta-slice} If $K$ is smoothly slice, then $\delta=1$ for $K$ and for its mirror image.
\item\label{itm:delta-even} If
\begin{equation}\label{eq:simple}
 \Sq^2: \KH^{0,1}(K;\Z/2) \rightarrow \KH^{2,1}(K;\Z/2)\ \text{is injective on}\ \rho(\ker e_*),
\end{equation}
then $\delta(K)$ is even, and no class $w$ satisfies \ref{itm:slice-primitive}--\ref{itm:slice-square}.
\end{enumerate}
\end{lemma}

\begin{proof}
% \item\label{itm:slice-primitive} $w$ generates a direct summand of $\KH^{0,1}(K;\Z)$ isomorphic to $\Z$;
% \item\label{itm:slice-kernel} $e_*w=0$ in $\KH^{-2,-3}(K;\Z)$;
% \item\label{itm:slice-square} $\Sq^2(\rho (w))=0$ in $\KH^{2,1}(K;\Z/2)$;
% \item\label{itm:slice-pairing}

This proof follows from the definitions and Theorem \ref{thm:slice}.
For \ref{itm:delta-unit}, assume that $\delta(K) = 1$, then the Smith normal form of the matrix of the pairing $g$ implies that there are generators of $A(K)$ and $\Gamma(K)$ which demonstrate $\delta(K) = 1$. Conversely, assume that Theorem \ref{thm:slice} holds for a pair $(g,w)$. Then \ref{itm:slice-kernel} and \ref{itm:slice-square} say that $w\in A(K)$, \ref{itm:slice-pairing} says that $g\in\Gamma(K)$ and $g(xw)=\pm1$, and \ref{itm:slice-pairing} implies \ref{itm:slice-primitive}.

Item \ref{itm:delta-slice} follows from Theorem~\ref{thm:slice} and \ref{itm:delta-unit}, because the mirror image of a slice knot is slice.

Lastly, to show \ref{itm:delta-even}, let $w\in A(K)$. Then $\rho(w)\in\rho(\ker e_*)$ and $\Sq^2(\rho w)=0$, so $\rho(w)=0$ by \eqref{eq:simple}, and $w$ is divisible by two. Hence all values $g(xw)$ are even. A class as in \ref{itm:slice-primitive} is not divisible by two, so it does not lie in $A(K)$.
\end{proof}

\subsection{The Conway knot}\label{sec:conway}

In this section we prove Lemma~\ref{lem:conway} and Theorem \ref{thm:main}. Let $D_C$ be the diagram in Figure~\ref{fig:conway}, with its crossings and edges numbered as shown there. The diagram has $n_-(D_C)=6$. 

\begin{lemma}\label{lem:conway}
Let $C$ be the Conway knot, with the diagram $D_C$ in Figure~\ref{fig:conway}. Then $\delta(C)=2$.
\end{lemma}

\begin{proof}
For this proof we write $g_{r,l}$ for the enhanced state in which the binary digit $c$ of $r$ is the smoothing of the crossing $c$, the circles of $D_r$ are ordered by their smallest edge label, and the binary digits of $l$ mark the circles labelled $x$. We write $Z^{i,j}$ and $B^{i,j}$ for the cocycles and coboundaries of $\CKH^{i,j}=\CKH^{i,j}(D_C)$.

\proofstep{the kernel of $e_*$}\label{step:conway-kernel} By \cite{KA}, $\KH^{0,1}(C;\Z)\cong\Z^2$ and $\KH^{-2,-3}(C;\Z)\cong\Z^2$. Consider the homomorphism
\[
 \Phi\colon \CKH^{0,1}\oplus \CKH^{-3,-3}\to \CKH^{1,1}\oplus \CKH^{-2,-3},\qquad
 \Phi(z,b)=(\partial z,\,ez-\partial b).
\]
A pair $(z,b)$ lies in $\ker\Phi$ exactly when $z$ is a cocycle and $ez=\partial b$, so the classes of the first components of $\ker\Phi$ form $\ker e_*$. The elements of the image of $\Phi$ whose first component vanishes form $e(Z^{0,1})+B^{-2,-3}$. Unimodular reduction of $\Phi$ gives
\[
 Z^{-2,-3}\big/\bigl(e(Z^{0,1})+B^{-2,-3}\bigr)\cong\Z\oplus\Z/4 ,
\]
so $e_*\colon\KH^{0,1}(C;\Z)\to\KH^{-2,-3}(C;\Z)$ has Smith normal form $\operatorname{diag}(4,0)$. The reduction also produces a cocycle $v\in Z^{0,1}$ and a cochain $b\in\CKH^{-3,-3}$ with $ev=\partial b$, such that $B^{0,1}+\Z v$ has rank one more than $B^{0,1}$ and $\CKH^{0,1}/(B^{0,1}+\Z v)$ is torsion-free. So the class of $v$ generates a direct summand of $\KH^{0,1}(C;\Z)$ that lies in $\ker e_*$. Since $\ker e_*$ has rank one, $\ker e_*=\Z v$.

\proofstep{the group $A(C)$}\label{step:conway-group} We reduce $v$ modulo two and apply formula \eqref{eq:sq2}. A direct computation shows that
\[
 \Sq^2(\rho v)=[g_{1005,3}+g_{1151,9}]\ne0\quad\text{in}\ \KH^{2,1}(C;\Z/2).
\]
Hence $\Sq^2(\rho(kv))=k\,\Sq^2(\rho(v))$ vanishes exactly when $k$ is even, and $A(C)=2\Z v$ by Step~\ref{step:conway-kernel}.

\proofstep{the pairing}\label{step:conway-pairing} By Step~\ref{step:conway-group}, $\delta(C)$ is twice the greatest common divisor of the integers $g(x \cdot v)$ with $g\in\Gamma(C)$. Let $E\subset\KH^{0,-1}(C;\Z)$ be the saturation of $e_*\KH^{2,3}(C;\Z)$, that is, the subgroup of all classes $z$ such that $nz\in e_*\KH^{2,3}(C;\Z)$ for some integer $n\ne0$ (which implies that the quotient $\KH^{0,-1}(C;\Z)/E$ is free). Since $\Z$ has no torsion, a homomorphism $\KH^{0,-1}(C;\Z)\to\Z$ vanishes on $e_*\KH^{2,3}(C;\Z)$ if and only if it vanishes on $E$, so $\Gamma(C)=\operatorname{Hom}(\KH^{0,-1}(C;\Z)/E,\Z)$. A direct computation shows that the class of $x\cdot v$ generates a direct summand of $\KH^{0,-1}(C;\Z)/E$. Hence there is an element $g\in\Gamma(C)$ with $g(x\cdot v)=1$, and $\delta(C)=2$.
\end{proof}

Lemma~\ref{lem:conway} and part~\ref{itm:delta-slice} of Lemma~\ref{lem:delta} imply the following theorem. For the Conway knot, Step~\ref{step:conway-group} already rules out a class satisfying conditions~\ref{itm:slice-primitive}--\ref{itm:slice-square} of Theorem~\ref{thm:slice}.

\begin{theorem}[Piccirillo \cite{Pic20}]\label{thm:main}
The Conway knot is not smoothly slice.
\end{theorem}

\begin{remark}\label{rem:both}
% The generator $v$ from Step~\ref{step:conway-kernel} of the proof of Lemma~\ref{lem:conway} satisfies conditions~\ref{itm:slice-primitive} and~\ref{itm:slice-kernel} of Theorem~\ref{thm:slice}. 
The conditions obtained from $y$-ified Khovanov homology alone do not obstruct the sliceness of $C$, see \cite[Remark~6.13]{San26b}. Let $\KT$ be the Kinoshita--Terasaka knot with chirality of the mutant of $C$. It is known that $\KT$ is slice and the Khovanov spectra of mutant knots $\KT$ and $C$ are stably homotopy equivalent \cite[Example 5.3]{LS14c}, so no condition on the Khovanov stable homotopy type can obstruct sliceness of $C$. Note that $\KT$ and $C$ are distinguished by the action of \(e\) on reduced rational Khovanov homology \cite[Theorem 5]{San26a}.
\end{remark}

\subsection{Other knots}\label{sec:others}
Following the steps in the proof of Lemma \ref{lem:conway} we used computer assistance in order to determine sliceness of other knots. 

\begin{corollary}\label{cor:forty}
For each of the following $40$ knots, $\delta=2$ for the knot or for its mirror image. Hence none of them is smoothly slice, by part~\ref{itm:delta-slice} of Lemma~\ref{lem:delta}. The group $\KH^{0,1}(K;\Z)$ is torsion-free for any of these knots. 
\begin{enumerate}[label=(\roman*)]
\item\label{itm:knots-injective} 13n3871, 13n3872, 13n3897, 14n3713, 14n4425, 14n5486, 14n9023, 14n11063, 14n18911, 15n17501, 15n53931, 15n94339, 15n95989, 15n95995, 15n117232, 15n120055, 15n121834, 15n121916, 15n122603, 15n130504, 15n132965, 15n138051, 15n144034, 15n146982, 15n154389.
\item\label{itm:knots-pairing} 13n65, 13n4582, 14n4621, 15n2810, 15n11287, 15n11570, 15n16056, 15n21905, 15n33471, 15n121598, 15n124496, 15n124640, 15n137921, 15n140327, 15n140449.
\end{enumerate}
The $25$ knots in~\ref{itm:knots-injective} satisfy \eqref{eq:simple}. The $15$ knots in~\ref{itm:knots-pairing} do not, and for them condition~\ref{itm:slice-pairing} of Theorem \ref{thm:slice} is used.
\end{corollary}

These are $40$ of the $55$ knots with at most $15$ crossings whose smooth slice status is left open in \cite[Table~1]{DG25}. In \cite[Theorem~3]{San26b}, one of the $55$, the knot 15n40402 was shown not to be slice (using \ref{itm:slice-primitive} and \ref{itm:slice-kernel} of Theorem \ref{thm:slice}). Our methods do not suffice for the remaining $14$ knots. The following remark shows the results of computing our obstructions on other notable knots. 

\begin{remark}\label{rem:census}
By the ribbon concordances recorded in the data of \cite{DG25} (see Table~12 there), $955$ further knots of their census, with $18$ or $19$ crossings, are concordant to one of the $40$ knots, hence not slice either. The knot 13n65 is the first knot in \cite[Figure~18]{Man26}. For two other knots of that figure, 16n68278 and 18nh$_{00000601}$, it holds that $\delta = 1$, hence $\delta$ does not obstruct sliceness of these two knots. See \cite{OS26} for a discussion on 18nh$_{00000601}$, and \cite{Avc26} for showing that 16n68278 is not slice. Condition \eqref{eq:simple} also holds for the knots 13n866, 15n25044, 17nh$_{0004389}$ and 19nh$_{000007003}$ of \cite{DG25}. These are the generalised Conway knots $C_{2,2},\dots,C_{2,5}$ of \cite{GP26}, which were known not to be slice \cite[Theorem~1.3]{GP26}.
\end{remark}

% \subsection*{Checks and programs}
% The computations required for the proof of Lemma~\ref{lem:conway} were obtained with two programs and the numbers in this section were obtained with a third program. All of the programs were tested with knots whose sliceness status was known. The programs are available at \repo, with instructions for running them.

\subsection*{Checks and programs}
Two programs independently verified the computations in the proof of Lemma~\ref{lem:conway}. A third program reproduced the numerical results in this section. It uses Sano's YUI package~\cite{YUI} to compute the action of $e_*$, as described in~\cite[Section~6.1]{San26a}, and the Python implementation of \texttt{KhovanovSteenrod}~\cite{KhovanovSteenrod} to compute the Lipshitz--Sarkar Steenrod square. The third program was tested on all knots with up to $12$ crossings. Out of $2819$ nonslice prime knots, $\delta$ obstructs $2170$ of them ($44$ of which are not obstructed without the use of Steenrod square) and $212$ out of $263$ nonslice composite knots with at most $12$ crossings. The programs and instructions for running them are available at \repo.

\providecommand{\bysame}{\leavevmode\hbox to3em{\hrulefill}\thinspace}
\providecommand{\MR}{\relax\ifhmode\unskip\space\fi MR }
% \MRhref is called by the amsart/book/proc definition of \MR.
\providecommand{\MRhref}[2]{%
  \href{http://www.ams.org/mathscinet-getitem?mr=#1}{#2}
}
\providecommand{\href}[2]{#2}

\end{document}